\documentclass[10pt]{amsart}

\usepackage[centertags]{amsmath}
\usepackage{amsfonts}
\usepackage{amssymb}
\usepackage{amsthm}
\usepackage{amscd}
\usepackage{amsxtra}
\usepackage{mathtools}
\usepackage{euscript}
\usepackage[T1]{fontenc}
\usepackage[english]{babel}
\usepackage[dvipsnames]{xcolor}
\usepackage{graphicx}
\usepackage{tabularx}
\usepackage[all,cmtip]{xy}
\usepackage{tikz-cd}
\usepackage{parskip}
\usepackage{hyperref}

\numberwithin{figure}{section}
\numberwithin{table}{section}
\numberwithin{equation}{section}

\theoremstyle{plain}
\newtheorem{theorem}{Theorem}[section]
\newtheorem{proposition}[theorem]{Proposition}
\newtheorem{lemma}[theorem]{Lemma}
\newtheorem{corollary}[theorem]{Corollary}

\theoremstyle{definition}
\newtheorem{definition}[theorem]{Definition}

\newtheorem{question}[theorem]{Question}

\theoremstyle{remark}

\newcommand{\cat}{\ensuremath{\mathrm{cat}}}

\newcommand{\id}{\ensuremath{\mathrm{id}}}
\newcommand{\TC}{\ensuremath{\mathrm{TC}}}

\newcommand{\W}{\widetilde{D}_{\mathrm{CP}}}
\newcommand{\C}{\operatorname{cat}_{\mathrm{CP}}}
\newcommand{\WT}{\widetilde{\operatorname{TC}}_{\mathrm{CP}}}

\newcommand{\Q}{\mathbb{Q}}

\title{Wedge-relative Clapp--Puppe Homotopic Distance}

\author{Nursultan Kuanyshov}

\address{Nursultan Kuanyshov, Suleyman Demirel University,
Kaskelen, Kazakhstan}

\email{nursultan.kuanyshov@sdu.edu.kz, kuanyshov.nursultan@gmail.com}



\begin{document}

\begin{abstract}
For maps $f,g:X\to Y$ and a nonnegative integer $m$, we
introduce the wedge-relative Clapp--Puppe homotopic distance,
defined by local homotopy factorizations of $(f,g)$ through
$Y\vee A$, where $A$ is a CW complex of dimension at most
$m$ and the restriction to $Y$ is the diagonal map.
For $m=0$, this invariant coincides with the homotopic
distance. Using Whitehead products, we distinguish it
from absolute Clapp--Puppe factorization and show that
an additive mixing inequality with the $m$-homotopic
distance fails. We establish mixed triangle and product
estimates and show that the usual triangle and product
inequalities fail at a fixed positive dimension.
Finally, we obtain dimensional and cohomological bounds
and compute the associated topological complexity of
spheres, tori, and complex projective spaces.
\end{abstract}

\maketitle

\section{Introduction}

Fox's dimensional generalization of Lusternik--Schnirelmann category \cite{fox} and the category of Clapp and Puppe \cite{CP} impose different conditions on the inclusion of an open subset $U\subset X$. In the former, every composite $P\to U\hookrightarrow X$ with $\dim P\le m$ is required to be null-homotopic; in the latter, the inclusion itself must factor up to homotopy through a CW complex of dimension at most $m$. Denote the resulting reduced categories by $\cat_m(X)$ and $\cat^m(X)$, respectively. Oprea and Strom \cite{OSmix} established the mixing inequality
$$
\cat(X)\le \cat_1(X)+\cat^1(X).
$$
The role of one-dimensional factorizations in category estimates was also studied in \cite{OSskeleta}. For the LS-category of maps, including homomorphisms of discrete groups, see \cite{DK,Knil,Ktor}.

Mac\'ias-Virg\'os and Mosquera-Lois \cite{distance} introduced the homotopic distance $D(f,g)$ of two maps $f,g:X\to Y$. It recovers the category of a map and Farber's topological complexity \cite{farber} by taking $g$ constant and by taking the two projections of $Y\times Y$, respectively. The $m$-homotopic distance $D_m(f,g)$ of Mac\'ias-Virg\'os, Mosquera-Lois and Oprea \cite{mDistance} extends Fox's construction to pairs of maps. A corresponding Clapp--Puppe factorization condition is not obtained simply by taking the category of $(f,g):X\to Y\times Y$: indeed, $\C^m((f,f))=\C^m(f)$, which need not vanish. This motivates a factorization condition relative to the diagonal. Related sectional and lifting category constructions are studied in \cite{AS,GC,DH}.

We define $\W^m(f,g)$ by requiring local homotopy factorizations
$$
(f,g)|_U\simeq (\Delta_Y\vee(\phi,\psi))\alpha,
\qquad \alpha:U\to Y\vee A,\quad \dim A\le m,
$$
where $\phi,\psi:A\to Y$ are pointed maps. The diagonal summand is unrestricted. We show that $\W^0=D$, that $\W^m(f,c)\le\C^m(f)$, and that $\W^m=D$ when the target is $m$-connected.

The distinction from absolute factorization is exhibited by Whitehead products. For $n>m\ge1$, let $f=[i_n,i_m]:S^{n+m-1}\to S^n\vee S^m$ be the product of the canonical inclusions. Theorem~\ref{whitehead} establishes
$$
\W^m(f,c)=0,\qquad \C^m(f)=D(f,c)=1.
$$
Since the domain is $m$-connected, $D_m(f,c)=0$. Thus the analogue $D(f,g)\le D_m(f,g)+\W^m(f,g)$ of the mixing inequality fails for every positive $m$. For $m\ge2$ the examples are simply connected. We also establish a mixing bound under a compatibility condition on the two covers.

The invariant satisfies a mixed triangle inequality with ordinary homotopic distance, but neither the triangle nor the product inequality holds with all terms replaced by $\W^m$. A cup-product obstruction from the diagonal kernel and a dimensional upper bound yield exact computations for spheres, tori, and complex projective spaces.

\section{Preliminaries}
Throughout the paper, spaces are assumed to be path-connected
CW complexes unless otherwise stated, and all categories and
distances are reduced. 
\begin{definition}[Homotopic distance \cite{distance}]
For maps $f,g:X\to Y$, the homotopic distance $D(f,g)$ is the least $k$ for which $X$ has an open cover $U_0,\ldots,U_k$ such that $f|_{U_i}\simeq g|_{U_i}$ for each $i$. 
\end{definition}
In particular $D(f,g)=0$ if and only if $f\simeq g$. For a chosen point $y_0$ of $Y$, write $c_{y_0}$ for the constant map with value $y_0$. Then the category of a map $f$ is $D(f,c_{y_0})$. Taking $f=\id_X$ gives $\cat(X)$. Taking the two projections $Y\times Y\to Y$ gives $\TC(Y)$.

\begin{definition}[Fox-type distance \cite{mDistance}]
An open set $U\subseteq X$ is $m$-homotopic for $(f,g)$ if for every CW complex $P$ of dimension at most $m$ and every map $h:P\to U$, the composites $f|_U h$ and $g|_U h$ are homotopic. The least size minus one of an open cover by such sets is denoted $D_m(f,g)$.
\end{definition}
Testing complexes of dimension exactly $m$ gives the same condition: for a nonempty test domain of smaller dimension, adjoin a disjoint copy of $D^m$ and extend the test map constantly on that component. One has $D_0(f,g)=0$ for path-connected $Y$, and $D_m(f,g)\le D_{m+1}(f,g)\le D(f,g)$. If $X$ has dimension at most $m$ and $D_m(f,g)=0$, taking the identity as test map shows $f\simeq g$.

\begin{definition}[Clapp--Puppe category of a map]
Write $\C^m(f)$ for the least $k$ such that there is an open cover $U_0,\ldots,U_k$ and for each $i$ a CW complex $A_i$ of dimension at most $m$ and maps $U_i\xrightarrow{a_i}A_i\xrightarrow{b_i}Y$ with $f|_{U_i}\simeq b_i a_i$. Write $\C^m(X)=\C^m(\id_X)$.
\end{definition}
In this definition the factorization space, rather than the domain of a testing map, is dimensionally restricted. The inequalities $\C^{m+1}(f)\le\C^m(f)\le\cat(f)$ follow immediately. We have $\C^0(f)=\cat(f)$ since a map through a discrete space is null-homotopic in a path-connected target.

We recall the following consequence of the covering lemma
of Oprea and Strom \cite{OSmix}.

\begin{lemma}\label{cover}
Let $X$ be a normal space and let
$\{U_0,\ldots,U_k\}$ and $\{V_0,\ldots,V_l\}$
be open covers of $X$. Then there exists an open
cover $\{W_0,\ldots,W_{k+l}\}$ of $X$ such that
each $W_s$ is a disjoint union of open sets,
each contained in some intersection $U_i\cap V_j$.
\end{lemma}

\section{Wedge-relative factorization}
Fix a zero-cell $y_0$ in $Y$. Write $\Delta_Y(y)=(y,y)$.
\begin{definition}\label{main}
An open subset $U\subseteq X$ is wedge-relative CP $m$-admissible for $(f,g)$ if there exist a pointed CW complex $(A,a_0)$ with $\dim A\le m$, a map $\alpha:U\to Y\vee A$, and pointed maps $\phi,\psi:A\to Y$ such that
$$
(f,g)|_U\simeq Q_{\phi,\psi}\alpha,
\qquad Q_{\phi,\psi}=\Delta_Y\vee(\phi,\psi).
$$
The notation on the right denotes the map from $Y\vee A$ to $Y\times Y$ given by the diagonal on $Y$ and by the pair $(\phi,\psi)$ on $A$. The wedge-relative Clapp--Puppe $m$-homotopic distance $\W^m(f,g)$ is the least $k$ for which $X$ admits a cover by $k+1$ admissible open sets. 
\end{definition}
The pointedness condition guarantees that $Q_{\phi,\psi}$ is well defined at the wedge point. It imposes no pointedness on $\alpha$. Equivalently, with $q_1=\id_Y\vee\phi$ and $q_2=\id_Y\vee\psi$, admissibility means
$$
f|_U\simeq q_1\alpha,\qquad g|_U\simeq q_2\alpha.
$$
Here each $q_i:Y\vee A\to Y$ restricts to the identity on the first summand. In particular the two coordinate maps are not arbitrary maps out of the wedge.

\begin{lemma}\label{glue}
Admissibility is preserved under restriction to open subsets and under disjoint unions of open subsets.
\end{lemma}
\begin{proof}
Let $U=\coprod_{j\in J}U_j$, where each $U_j$ is open and admissible. Choose witnesses $A_j,\alpha_j,\phi_j,\psi_j$ for $U_j$. The CW complex $A=\bigvee_{j\in J}A_j$ has dimension at most $m$. Since the maps $\phi_j$ and $\psi_j$ preserve the distinguished points, they induce maps $\phi,\psi:A\to Y$. Let $e_j:Y\vee A_j\to Y\vee A$ be the canonical inclusion. By construction,
$$
 Q_{\phi,\psi}e_j=Q_{\phi_j,\psi_j}.
$$
Define $\alpha:U\to Y\vee A$ by $\alpha|_{U_j}=e_j\alpha_j$. The sets $U_j$ are disjoint and open, so this defines a continuous map. On each $U_j$ we have
$$
 Q_{\phi,\psi}\alpha|_{U_j}=Q_{\phi_j,\psi_j}\alpha_j\simeq(f,g)|_{U_j}.
$$
The homotopies combine to a homotopy on $U\times I$, since the sets $U_j\times I$ form a disjoint open cover. Hence $U$ is admissible. The restriction assertion follows by restricting a witness and its homotopy.
\end{proof}
\begin{proposition}\label{basic}
For maps $f,g:X\to Y$ the following hold:
\begin{enumerate}
\item $\W^m(f,g)=\W^m(g,f)$.
\item If $f\simeq f'$ and $g\simeq g'$, then $\W^m(f,g)=\W^m(f',g')$.
\item $\W^m(f,f)=0$.
\item $\W^{m+1}(f,g)\le\W^m(f,g)\le D(f,g)$.
\end{enumerate}
\end{proposition}
\begin{proof}
(1) Let $\tau:Y\times Y\to Y\times Y$ interchange the factors. Since $\tau Q_{\phi,\psi}=Q_{\psi,\phi}$, any witness for $(f,g)$ is a witness for $(g,f)$ after interchanging $\phi$ and $\psi$. Applying the same argument in reverse proves equality.

(2) The given homotopies restrict to a homotopy $(f,g)|_U\simeq(f',g')|_U$ on every open set $U$. Consequently the two pairs have exactly the same admissible open sets.

(3) Take $A=\{a_0\}$ and let $\phi(a_0)=\psi(a_0)=y_0$. If $j_Y:Y\to Y\vee A$ is the canonical inclusion, set $\alpha=j_Y f$. Then
$$
 Q_{\phi,\psi}\alpha=\Delta_Y f=(f,f).
$$
Thus $X$ is admissible for $(f,f)$.

(4) A witness in dimension $m$ is also a witness in dimension $m+1$. If $f|_U\simeq g|_U$, then $(f,g)|_U\simeq(f,f)|_U$. By the construction in (3), $U$ is admissible. Applying this to a cover realizing $D(f,g)$ proves the second inequality when that distance is finite; otherwise the inequality is automatic.
\end{proof}
\begin{proposition}\label{zero}
If $Y$ is path-connected, then $\W^0(f,g)=D(f,g)$.
\end{proposition}
\begin{proof}
Suppose $U$ is admissible with $\dim A=0$. The maps $\phi$ and $\psi$ on the discrete complex $A$ are homotopic relative to the distinguished point by choosing a path between their values on each other point. Together with the constant homotopy of $\id_Y$ this gives a homotopy between the two coordinate maps $q_1,q_2$ on $Y\vee A$. Composing with $\alpha$ proves $f|_U\simeq g|_U$. Thus $D\le\W^0$ and Proposition \ref{basic} gives equality.
\end{proof}

\begin{proposition}\label{functor}
Let $f,g:X\to Y$, $a:X'\to X$, and $b:Y\to Z$
be continuous maps. Then
$$
\W^m(fa,ga)\leq\W^m(f,g),\qquad
\W^m(bf,bg)\leq\W^m(f,g).
$$
\end{proposition}

\begin{proof}
The first inequality follows by pulling back an
admissible cover along $a$.

For the second inequality, by the homotopy extension
property and Proposition~\ref{basic}, we may assume
that $b$ is pointed. Let $U\subseteq X$ be admissible
for $(f,g)$ with a factorization
$$
(f,g)|_U\simeq Q_{\phi,\psi}\alpha.
$$
Since
$$
Q_{b\phi,b\psi}(b\vee\id_A)
=(b\times b)Q_{\phi,\psi},
$$
we obtain
$$
(bf,bg)|_U
\simeq Q_{b\phi,b\psi}(b\vee\id_A)\alpha.
$$
Thus $U$ is admissible for $(bf,bg)$, which proves
the second inequality.
\end{proof}

Applying Proposition~\ref{functor} to the identity map
with different choices of basepoints shows that
$\W^m(f,g)$ is independent of the choice of basepoint.

\begin{corollary}
The wedge-relative Clapp--Puppe homotopic distance
$\W^m(f,g)$ is a homotopy invariant.
\end{corollary}

\begin{proof}
This follows from Propositions~\ref{basic} and \ref{functor}.
\end{proof}

\begin{proposition}\label{connectedtarget}
Let $Y$ be a path-connected CW complex.
Then the following conditions are equivalent:
\begin{enumerate}
\item $Y$ is $m$-connected.
\item $\W^m(f,g)=D(f,g)$ for every CW complex
$X$ and all maps $f,g:X\to Y$.
\end{enumerate}
\end{proposition}

\begin{proof}
$(1)\Rightarrow(2)$.
Let $U\subseteq X$ be admissible for $(f,g)$
with a factorization
$$
(f,g)|_U\simeq Q_{\phi,\psi}\circ\alpha,
$$
where $\dim A\leq m$.
Since $Y$ is $m$-connected, the maps
$\phi,\psi:A\to Y$ are null-homotopic relative
to the basepoint of $A$. Thus
$$
\id_Y\vee\phi\simeq\id_Y\vee\psi,
$$
and consequently
$$
f|_U\simeq(\id_Y\vee\phi)\circ\alpha
\simeq(\id_Y\vee\psi)\circ\alpha\simeq g|_U.
$$
Hence $D(f,g)\leq\W^m(f,g)$.
The reverse inequality follows from
Proposition~\ref{basic}.

$(2)\Rightarrow(1)$.
Suppose that $\pi_k(Y)\neq 0$ for some
$1\leq k\leq m$. Let $f:S^k\to Y$ represent
a nonzero element of $\pi_k(Y)$ and let
$c:S^k\to Y$ be the constant map.
Taking $A=S^k$, $\phi=f$, $\psi=c$, and
$\alpha=j_A:S^k\to Y\vee S^k$, we obtain
$$
Q_{f,c}\circ j_A=(f,c).
$$
Since $k\leq m$, it follows that
$\W^m(f,c)=0$. On the other hand,
$f$ is not freely null-homotopic, since the fundamental group action on $\pi_k(Y)$ preserves the zero element. Hence
$$
D(f,c)=1,
$$
contrary to $(2)$.
\end{proof}

\section{Comparison with absolute factorization}

\begin{definition}
Let $f,g:X\to Y$ be continuous maps. Define
$D_{\mathrm{CP}}^m(f,g)$ to be the least integer
$k\geq 0$ such that $X$ admits an open cover
$\{U_0,\ldots,U_k\}$, where each $U_i$ is a disjoint
union of open subsets $U_i'$ and $U_i''$ satisfying
the following conditions:
\begin{enumerate}
\item There exist a CW complex $A_i$ with
$\dim A_i\leq m$ and maps
$$
a_i:U_i'\to A_i,\qquad b_i:A_i\to Y\times Y
$$
such that $(f,g)|_{U_i'}\simeq b_i a_i$.
\item $f|_{U_i''}\simeq g|_{U_i''}$.
\end{enumerate}
Either of the subsets $U_i'$ and $U_i''$ may be empty.
If no such finite cover exists, we set
$D_{\mathrm{CP}}^m(f,g)=\infty$.
\end{definition}

\begin{proposition}\label{compare}
For any maps $f,g:X\to Y$, one has
$$
\W^m(f,g)\leq D_{\mathrm{CP}}^m(f,g)
\leq D(f,g).
$$
\end{proposition}

\begin{proof}
Let $U=U'\sqcup U''$ be an admissible open set
for $D_{\mathrm{CP}}^m(f,g)$ and let
$$
(f,g)|_{U'}\simeq ba,
$$
where $a:U'\to A$, $b=(b_1,b_2):A\to Y\times Y$,
and $\dim A\leq m$.

Set $A_+=A\sqcup\{a_0\}$ and extend $b_1$ and $b_2$
to pointed maps $\phi,\psi:A_+\to Y$ by setting
$\phi(a_0)=\psi(a_0)=y_0$.
Define $\alpha:U\to Y\vee A_+$ by
$$
\alpha(x)=
\begin{cases}
j_{A_+}(a(x)), & x\in U',\\
j_Y(f(x)), & x\in U'',
\end{cases}
$$
where $j_{A_+}$ and $j_Y$ are the canonical inclusions.

Since $U'$ and $U''$ are disjoint open subsets,
the map $\alpha$ is continuous. On $U'$ we have
$$
Q_{\phi,\psi}\alpha|_{U'}=ba
\simeq(f,g)|_{U'},
$$
whereas on $U''$ we have
$$
Q_{\phi,\psi}\alpha|_{U''}
=(f,f)|_{U''}\simeq(f,g)|_{U''}.
$$
Hence $Q_{\phi,\psi}\alpha\simeq(f,g)|_U$.
Since $\dim A_+\leq m$, the set $U$ is
wedge-relative admissible. This proves the first
inequality.

The second inequality follows by taking
$U'=\varnothing$ on each open set of a cover
realizing $D(f,g)$.
\end{proof}

\begin{proposition}\label{catcomparison}
For any maps $f,g:X\to Y$, one has
$$
\W^m(f,g)
\leq D_{\mathrm{CP}}^m(f,g)
\leq\C^m((f,g))
\leq\C^m(X).
$$
Moreover,
$$
D_{\mathrm{CP}}^m(f,c_{y_0})=\C^m(f).
$$
\end{proposition}

\begin{proof}
The first inequality follows from
Proposition~\ref{compare}.
Every open set on which $(f,g)$ factors up to
homotopy through an at most $m$-dimensional CW
complex is admissible for $D_{\mathrm{CP}}^m(f,g)$
by taking $U''=\varnothing$.
Hence
$$
D_{\mathrm{CP}}^m(f,g)\leq\C^m((f,g)).
$$
The last inequality follows by composing a local
factorization of $\id_X$ with $(f,g)$. To prove the equality, observe that any factorization
$f|_U\simeq ba$ through a CW complex $A$ of dimension at most $m$ induces a factorization
$$(f,c_{y_0})|_U\simeq(b,c_{y_0})a$$
through the same complex. Therefore,
$D_{\mathrm{CP}}^m(f,c_{y_0})\leq\C^m(f).$

Conversely, let $U=U'\sqcup U''$ be admissible
for $D_{\mathrm{CP}}^m(f,c_{y_0})$.
On $U'$ there is a factorization
$f|_{U'}\simeq ba$ through a CW complex $A$ with $\dim A\leq m$,
obtained by projecting the given factorization
onto the first coordinate.
On $U''$ we have $f|_{U''}\simeq c_{y_0}$.

Define maps
$\widetilde a:U\to A\sqcup\{*\},\widetilde b:A\sqcup\{*\}\to Y$
by
$\widetilde a|_{U'}=a,\widetilde a|_{U''}=c_*,$
and
$\widetilde b|_A=b,\widetilde b(*)=y_0.$
Then
$$f|_U\simeq\widetilde b\widetilde a.$$
Since $\dim(A\sqcup\{*\})\leq m$, we obtain
$\C^m(f)\leq D_{\mathrm{CP}}^m(f,c_{y_0}),$
which completes the proof.
\end{proof}

\section{Dimension bounds}

\begin{theorem}\label{dimension}
Let $X$ be a finite polyhedron of dimension $d$.
Then for any maps $f,g:X\to Y$ and any $m\geq 0$,
$$
\W^m(f,g)\leq\C^m(X)
\leq\left\lfloor\frac{d}{m+1}\right\rfloor.
$$
\end{theorem}

\begin{proof}
Let $K$ be a finite simplicial complex with $X=|K|$.
Assign to each vertex of the barycentric subdivision
$\operatorname{sd}K$ the dimension of the corresponding
simplex of $K$. The vertices of any simplex of
$\operatorname{sd}K$ have distinct colors.

Set $r=\lfloor d/(m+1)\rfloor$ and partition
$\{0,\ldots,d\}$ into $r+1$ blocks
$B_0,\ldots,B_r$, each containing at most $m+1$
elements. Let $L_i$ be the full subcomplex of
$\operatorname{sd}K$ spanned by the vertices whose
colors belong to $B_i$. Then $\dim L_i\leq m$.

For each $i$, let
$$
U_i=\left\{x\in X:
\sum_{v\in V(L_i)}t_v(x)>0\right\},
$$
where $t_v(x)$ denotes the barycentric coordinate
of $x$ corresponding to the vertex $v$.
The sets $U_0,\ldots,U_r$ form an open cover of $X$.

Define a retraction $r_i:U_i\to |L_i|$ by
$$
r_i(x)=
\sum_{v\in V(L_i)}
\frac{t_v(x)}
{\sum_{w\in V(L_i)}t_w(x)}v.
$$
Since $L_i$ is a full subcomplex, $x$ and $r_i(x)$
belong to a common simplex of $\operatorname{sd}K$.
The straight-line homotopy
$$
H_i(x,t)=(1-t)x+tr_i(x)
$$
defines a strong deformation retraction of $U_i$
onto $|L_i|$. In particular, the inclusion
$U_i\hookrightarrow X$ factors up to homotopy as
$$
U_i\xrightarrow{r_i}|L_i|\hookrightarrow X.
$$
Since $\dim L_i\leq m$, we obtain
$$
\C^m(X)\leq r
=\left\lfloor\frac{d}{m+1}\right\rfloor.
$$
The first inequality follows from
Proposition~\ref{catcomparison}.
\end{proof}

\begin{corollary}\label{dimensionzero}
Let $X$ be a finite polyhedron of dimension $d$.
If $m\geq d$, then $\W^m(f,g)=0$ for all maps
$f,g:X\to Y$.
\end{corollary}

\begin{proposition}\label{missingcells}
Let $f:X\to Y$ be a map between CW complexes.
If $Y$ has no cells of dimension $m+1$, then
$$
\C^m(f)=\C^{m+1}(f).
$$
\end{proposition}

\begin{proof}
Let $U\subseteq X$ be admissible for $\C^{m+1}(f)$.
Then there exist a CW complex $A$ with $\dim A\leq m+1$
and maps $a:U\to A$ and $b:A\to Y$ such that
$f|_U\simeq ba$.

By cellular approximation, we may assume that $b$
is cellular. Since $Y$ has no cells of dimension
$m+1$, we have
$$
b(A)\subseteq Y^{(m+1)}=Y^{(m)}.
$$
Thus $f|_U$ factors up to homotopy through the
CW complex $Y^{(m)}$ of dimension at most $m$.
Consequently,
$$
\C^m(f)\leq\C^{m+1}(f).
$$
The reverse inequality follows from monotonicity.
\end{proof}

\begin{corollary}\label{evencells}
Let $Y$ be a CW complex with only even-dimensional
cells. Then for every map $f:X\to Y$ and every
$k\geq 0$,
$$
\C^{2k}(f)=\C^{2k+1}(f).
$$
\end{corollary}

\begin{proof}
Apply Proposition~\ref{missingcells} with $m=2k$.
\end{proof}

\section{Cohomological estimates}

Throughout this section, cohomology is taken with
coefficients in a commutative ring $R$ with identity.
Let
$$
J(Y)=\ker\bigl(
\Delta_Y^*:H^*(Y\times Y;R)\to H^*(Y;R)
\bigr)
$$
and denote by
$$
J_{>m}(Y)=
\bigoplus_{q>m}
\bigl(J(Y)\cap H^q(Y\times Y;R)\bigr)
$$
the ideal of elements of $J(Y)$ concentrated in
degrees greater than $m$.

\begin{lemma}\label{vanish}
Let $U\subseteq X$ be wedge-relative CP
$m$-admissible for $(f,g)$.
Then
$$
((f,g)|_U)^*u=0
$$
for every $u\in J_{>m}(Y)$.
\end{lemma}

\begin{proof}
It suffices to consider a homogeneous class
$u\in J(Y)$ of degree $q>m$.
By admissibility, there exist a pointed CW complex
$A$ with $\dim A\leq m$, pointed maps
$\phi,\psi:A\to Y$, and a map
$\alpha:U\to Y\vee A$ such that
$$
(f,g)|_U\simeq Q_{\phi,\psi}\alpha.
$$
Let $j_Y:Y\to Y\vee A$ and $j_A:A\to Y\vee A$
be the canonical inclusions. Then
$$
j_Y^*Q_{\phi,\psi}^*u=\Delta_Y^*u=0
$$
and
$$
j_A^*Q_{\phi,\psi}^*u=(\phi,\psi)^*u=0,
$$
where the latter equality follows from
$H^q(A;R)=0$.

Since $q>0$, the restriction homomorphism
$$
(j_Y^*,j_A^*):
H^q(Y\vee A;R)\longrightarrow
H^q(Y;R)\oplus H^q(A;R)
$$
is an isomorphism. Hence $Q_{\phi,\psi}^*u=0$.
It follows that
$$
((f,g)|_U)^*u
=\alpha^*Q_{\phi,\psi}^*u=0.
$$
\end{proof}

\begin{theorem}\label{cohom}
Let $f,g:X\to Y$ be continuous maps.
If there exist classes
$u_1,\ldots,u_r\in J_{>m}(Y)$ such that
$(f,g)^*(u_1\cdots u_r)\neq 0,$
then
$\W^m(f,g)\geq r.$
\end{theorem}

\begin{proof}
Suppose that $\W^m(f,g)\leq r-1$ and let
$\{U_1,\ldots,U_r\}$ be an admissible open cover
of $X$, repeating sets if necessary.
Set $a_i=(f,g)^*u_i$.
By Lemma~\ref{vanish}, we have $a_i|_{U_i}=0$.

The exact sequence of the pair $(X,U_i)$ gives
a class $\bar a_i\in H^*(X,U_i;R)$ whose image
in $H^*(X;R)$ is $a_i$.
Since the sets $U_i$ are open, the relative cup
product yields
$$
\bar a_1\cdots\bar a_r
\in H^*\left(X,\bigcup_{i=1}^r U_i;R\right)
=H^*(X,X;R)=0.
$$
Passing to absolute cohomology, we obtain
$$
(f,g)^*(u_1\cdots u_r)
=a_1\cdots a_r=0,
$$
a contradiction.
\end{proof}

\begin{corollary}\label{constantcohom}
Let $f:X\to Y$ be a continuous map.
If there exist homogeneous classes
$a_1,\ldots,a_r\in H^*(Y;R)$ of degrees greater
than $m$ such that
$f^*(a_1\cdots a_r)\neq 0,$ then
$\W^m(f,c_{y_0})\geq r.$
\end{corollary}

\begin{proof}
For each $i$, set
$$
u_i=\operatorname{pr}_1^*a_i
-\operatorname{pr}_2^*a_i.
$$
Then $u_i\in J_{>m}(Y)$ and
$(f,c_{y_0})^*u_i=f^*a_i$.
The assertion follows from Theorem~\ref{cohom}.
\end{proof}

\section{Whitehead products}\label{sec:white}
We use the classical Whitehead product, including the case in which one entry belongs to the fundamental group.

\begin{theorem}\label{whitehead}
Let $n>m\geq 1$ and put
$$
X=S^{n+m-1},\qquad Y=S^n\vee S^m.
$$
Let $i_n:S^n\to Y$ and $i_m:S^m\to Y$ be the
canonical inclusions. If $f=[i_n,i_m]$ and
$c:X\to Y$ is the constant map at the basepoint,
then
$$
\W^m(f,c)=0,
\qquad
\C^m(f)=D(f,c)=1.
$$
\end{theorem}

\begin{proof}
Let $A=S^m$ and let $j_Y:Y\to Y\vee A$ and $j_A:A\to Y\vee A$ be the inclusions. Choose a representative $\alpha$ of $[j_Yi_n,j_A]$. Put $q_1=\id_Y\vee i_m$ and $q_2=\id_Y\vee c_A$, where $c_A:A\to Y$ is constant at the basepoint. Naturality gives, in $\pi_{n+m-1}(Y)$,
$$
[q_1\alpha]=[i_n,i_m],\qquad [q_2\alpha]=[i_n,0]=0.
$$
Taking representatives and combining the two homotopies yields $(f,c)\simeq(q_1,q_2)\alpha$. Since $\dim A=m$, Definition~\ref{main} gives $\W^m(f,c)=0$.

To see that $f$ is not null-homotopic, recall the standard attaching-map description of the Whitehead product (see \cite{whiteheadbook}): $S^n\times S^m$ is obtained from $Y$ by attaching one $(n+m)$-cell along $f$ (up to orientation). If $f$ were null-homotopic, the product would be homotopy equivalent to $Y\vee S^{n+m}$. All products of positive-degree rational cohomology classes of the latter space vanish. In contrast, the product of the pullbacks of the fundamental cohomology classes of $S^n$ and $S^m$ is nonzero in $H^{n+m}(S^n\times S^m;\Q)$ by the K\"unneth theorem. This contradiction applies also when $m=1$. Thus $D(f,c)>0$, and $D(f,c)\le\cat(X)=1$.

Suppose $\C^m(f)=0$. Choose maps $a:X\to B$ and $b:B\to Y$ with $\dim B\le m$ and $f\simeq ba$. By cellular approximation replace $b$ by a cellular map. Since $n>m$, the $m$-skeleton of $Y$ is $S^m$, so $b=i_m b'$ for a map $b':B\to S^m$. Let $r:Y\to S^m$ be the retraction. Naturality gives $rf\simeq c$, since $ri_n$ is constant. But $rf\simeq ri_m b'a=b'a$. Hence $f\simeq i_m b'a\simeq c$, a contradiction. Therefore $\C^m(f)>0$. The inequality $\C^m(f)\le\cat(X)=1$ completes the proof.
\end{proof}

\begin{corollary}
For every $m\ge1$ the inequality $\W^m(f,g)\le D_{\mathrm{CP}}^m(f,g)$ can be strict on finite CW complexes. For $m\ge2$ the spaces may be chosen simply connected.
\end{corollary}
\begin{proof}
Apply Theorem \ref{whitehead} and the equality in Proposition \ref{catcomparison}.
\end{proof}
\begin{proposition}[Iterated Whitehead products]\label{generalwhite}
Let $Y$ be simply connected, let $u:S^p\to Y$ and $v:S^q\to Y$ be pointed maps with $p,q\ge2$ and $q\le m$. Then
$$
\W^m([u,v],c)=0.
$$
More generally the same is true for any iterated Whitehead product of pointed sphere maps of dimensions at least two in which at least one entry has sphere dimension at most $m$.
\end{proposition}
\begin{proof}
Let $w$ be an iterated Whitehead product of maps $u_i:S^{d_i}\to Y$, and choose an index $j$ with $d_j\le m$. Put $A=S^{d_j}$ and let $\alpha$ be the iterated product with the same bracketing as $w$, replacing the $j$-th entry by $j_A$ and every other entry by $j_Yu_i$. Set $q_1=\id_Y\vee u_j$ and $q_2=\id_Y\vee c_A$. By naturality $q_1\alpha$ represents $w$. The product representing $q_2\alpha$ has zero in the $j$-th entry; successive application of $[0,v]=[v,0]=0$ along the brackets containing that entry gives $q_2\alpha\simeq c$. Hence $(w,c)\simeq(q_1,q_2)\alpha$, and $\dim A\le m$ gives the assertion. The binary case is obtained by taking $w=[u,v]$ and $j=2$.
\end{proof}

\section{Mixing inequalities}

Consider the analogue of the additive mixing inequality
for homotopic distance:
\begin{equation}\label{mix}
D(f,g)\stackrel{?}{\leq}D_m(f,g)+\W^m(f,g).
\end{equation}
The following results show that \eqref{mix} does not
hold in general.

\begin{lemma}\label{connecttest}
If $X$ is $m$-connected, then $D_m(f,g)=0$
for all maps $f,g:X\to Y$.
\end{lemma}

\begin{proof}
Let $a:P\to X$ be a map from a CW complex
$P$ of dimension at most $m$.
Since $X$ is $m$-connected, the map $a$ is
null-homotopic. Thus, for some $x_0\in X$,
$$
fa\simeq c_{f(x_0)}
\simeq c_{g(x_0)}
\simeq ga,
$$
where the middle homotopy follows from the
path-connectedness of $Y$.
Hence $D_m(f,g)=0$.
\end{proof}

\begin{theorem}\label{mixfalse}
For every $m\geq 1$, there exist maps
$f,g:X\to Y$ between finite CW complexes such that
$$
D_m(f,g)=\W^m(f,g)=0,
\qquad D(f,g)=1.
$$
Moreover, $g$ may be chosen to be constant,
and for $m\geq 2$ the spaces $X$ and $Y$
may be chosen simply connected.
\end{theorem}

\begin{proof}
Let $n>m$ and consider the maps
$$
f=[i_n,i_m],\qquad g=c,
$$
from $S^{n+m-1}$ to $S^n\vee S^m$,
as in Theorem~\ref{whitehead}.
Since $n+m-2\geq m$, the sphere $S^{n+m-1}$
is $m$-connected. By Lemma~\ref{connecttest},
$D_m(f,g)=0.$
Theorem~\ref{whitehead} gives
$\W^m(f,g)=0, D(f,g)=1.$
For $m\geq 2$, both the domain and the target
are simply connected.
\end{proof}

\subsection{A sufficient condition for additive mixing}

\begin{proposition}\label{conditional}
Let $X$ be normal, and let
$\{U_0,\ldots,U_k\}$ and $\{V_0,\ldots,V_l\}$
be open covers of $X$, where each $U_i$
is $m$-homotopic for $(f,g)$.
Suppose that, for every $i,j$, the inclusion
$$
\iota_{ij}:U_i\cap V_j\hookrightarrow U_i
$$
factors up to homotopy through a CW complex
of dimension at most $m$.
Then
$$
D(f,g)\leq k+l.
$$
\end{proposition}

\begin{proof}
By hypothesis, for each $i,j$ there exist
a CW complex $P_{ij}$ with $\dim P_{ij}\leq m$
and maps
$$
a_{ij}:U_i\cap V_j\to P_{ij},
\qquad
b_{ij}:P_{ij}\to U_i
$$
such that $\iota_{ij}\simeq b_{ij}a_{ij}$.
Since $U_i$ is $m$-homotopic for $(f,g)$,
$$
f|_{U_i}b_{ij}\simeq g|_{U_i}b_{ij}.
$$
Consequently,
$$f|_{U_i\cap V_j}=f|_{U_i}\iota_{ij}\simeq f|_{U_i}b_{ij}a_{ij}\simeq g|_{U_i}b_{ij}a_{ij}\simeq g|_{U_i}\iota_{ij}=g|_{U_i\cap V_j}.$$

By Lemma~\ref{cover}, there exists an open cover
$\{W_0,\ldots,W_{k+l}\}$ of $X$ such that
each $W_s$ is a disjoint union of open subsets
contained in intersections $U_i\cap V_j$.
The homotopies on these subsets combine to give
$f|_{W_s}\simeq g|_{W_s}$.
Hence $D(f,g)\leq k+l$.
\end{proof}

\begin{corollary}
If $D_m(f,g)=0$, then
$$
D(f,g)\leq\C^m(X).
$$
\end{corollary}

\begin{proof}
Let $V\subseteq X$ be admissible for $\C^m(X)$.
Then there exist a CW complex $P$ with
$\dim P\leq m$ and maps $a:V\to P$ and
$b:P\to X$ such that the inclusion
$\iota_V:V\hookrightarrow X$ satisfies
$\iota_V\simeq ba$.
Since $D_m(f,g)=0$, we have $fb\simeq gb$.
It follows that
$$
f|_V\simeq fba\simeq gba\simeq g|_V.
$$
Thus every admissible cover for $\C^m(X)$
is a homotopic cover for $(f,g)$.
\end{proof}

\section{Triangle and product inequalities}

\subsection{A mixed triangle inequality}

\begin{theorem}\label{mixedtriangle}
Let $X$ be normal. For any maps $f,g,h:X\to Y$,
$$
\begin{aligned}
\W^m(f,h)&\leq\W^m(f,g)+D(g,h),\\
\W^m(f,h)&\leq D(f,g)+\W^m(g,h).
\end{aligned}
$$
\end{theorem}

\begin{proof}
Suppose that $k=\W^m(f,g)$ and $l=D(g,h)$
are finite.
Let $\{U_0,\ldots,U_k\}$ be an admissible
cover for $(f,g)$, and let
$\{V_0,\ldots,V_l\}$ be an open cover of $X$
such that $g|_{V_j}\simeq h|_{V_j}$ for each $j$.

For each $i$, choose an admissible factorization
$$
(f,g)|_{U_i}\simeq
Q_{\phi_i,\psi_i}\alpha_i.
$$
On $E_{ij}=U_i\cap V_j$ we have
$$
(f,h)|_{E_{ij}}
\simeq(f,g)|_{E_{ij}}
\simeq Q_{\phi_i,\psi_i}\alpha_i|_{E_{ij}}.
$$
Hence every $E_{ij}$ is admissible for $(f,h)$.

By Lemma~\ref{cover}, there exists an open cover
$\{W_0,\ldots,W_{k+l}\}$ of $X$ such that
each $W_s$ is a disjoint union of open subsets
contained in the intersections $E_{ij}$.
By Lemma~\ref{glue}, each $W_s$ is admissible
for $(f,h)$. Therefore,
$$
\W^m(f,h)\leq k+l.
$$
The second inequality follows from the first
by symmetry of both distances.
\end{proof}

\begin{theorem}\label{trianglefalse}
For every $m\geq 1$, there exist maps
$f,g,h:X\to Y$ between finite CW complexes
such that
$$
\W^m(f,g)=\W^m(g,h)=0,
\qquad
\W^m(f,h)=1.
$$
For $m\geq 2$, the spaces $X$ and $Y$
may be chosen simply connected.
\end{theorem}

\begin{proof}
Let $X=S^m\times S^m$, $Y=S^m$, and take
$$
f=p_1,\qquad g=c,\qquad h=p_2,
$$
where $p_1$ and $p_2$ are the canonical projections.
Since the pairs $(f,g)$ and $(g,h)$ factor
through $S^m$, Proposition~\ref{catcomparison}
gives
$$
\W^m(f,g)=\W^m(g,h)=0.
$$

Let $a$ be a generator of $H^m(S^m;\Q)$.
By the K\"unneth theorem, the class
$$
u=p_1^*a\smile p_2^*a
\in H^{2m}(S^m\times S^m;\Q)
$$
is nonzero. Moreover,
$\Delta_Y^*u=a^2=0.$
Since $2m>m$, we have $u\in J_{>m}(Y)$.
As $(f,h)=\id_X$, it follows that
$(f,h)^*u=u\neq 0.$
By Theorem~\ref{cohom},
$\W^m(f,h)\geq 1.$
On the other hand, Theorem~\ref{dimension} gives
$$
\W^m(f,h)
\leq\C^m(S^m\times S^m)
\leq\left\lfloor\frac{2m}{m+1}\right\rfloor
=1.
$$
Therefore $\W^m(f,h)=1$.
For $m\geq 2$, both $X$ and $Y$ are
simply connected.
\end{proof}

\subsection{Product estimates}

\begin{theorem}\label{productbounds}
Let $f,g:X\to Y$ and $f',g':X'\to Y'$
be maps with nonempty domains.
Then
$$
\max\{\W^m(f,g),\W^m(f',g')\}
\leq\W^m(f\times f',g\times g').
$$
If $X\times X'$ is normal, then
$$
\W^m(f\times f',g\times g')
\leq D(f,g)+D(f',g').
$$
\end{theorem}

\begin{proof}
Choose a point $x'_0\in X'$ and let
$i:X\to X\times X'$ be given by
$i(x)=(x,x'_0)$.
Let $p:Y\times Y'\to Y$ be the first projection.
Since
$$
p(f\times f')i=f,\qquad
p(g\times g')i=g,
$$
Proposition~\ref{functor} gives
$$
\W^m(f,g)
\leq\W^m(f\times f',g\times g').
$$
Interchanging the factors gives the other
lower bound.

For the upper bound, suppose that
$k=D(f,g)$ and $l=D(f',g')$ are finite.
Choose open covers
$\{U_0,\ldots,U_k\}$ of $X$ and
$\{V_0,\ldots,V_l\}$ of $X'$ such that
$$
f|_{U_i}\simeq g|_{U_i},
\qquad
f'|_{V_j}\simeq g'|_{V_j}.
$$
Then
$$
(f\times f')|_{U_i\times V_j}
\simeq
(g\times g')|_{U_i\times V_j}.
$$
Applying Lemma~\ref{cover} to the covers
$\{U_i\times X'\}_{i=0}^k$ and
$\{X\times V_j\}_{j=0}^l$ gives
$$
D(f\times f',g\times g')\leq k+l.
$$
The assertion follows from
Proposition~\ref{basic}.
\end{proof}

The preceding upper bound cannot, in general,
be replaced by the sum of the wedge-relative
distances of the factors.

\begin{theorem}\label{productfalse}
For every $m\geq 1$, there exist maps
$f,g:X\to Y$ and $f',g':X'\to Y'$
between finite CW complexes such that
$$
\W^m(f,g)=\W^m(f',g')=0,
$$
whereas
$$
\W^m(f\times f',g\times g')=1.
$$
For $m\geq 2$, all the spaces may be chosen
simply connected.
\end{theorem}

\begin{proof}
Let $N\geq 2$ and take
$$
f=g=\id_{S^N},\qquad
f'=\id_{S^m},\qquad g'=c_{y_0}.
$$
By Proposition~\ref{basic},
$\W^m(f,g)=0$. Since $\dim S^m=m$,
Proposition~\ref{catcomparison} gives
$\W^m(f',g')=0$.

Set $Z=S^N\times S^m$ and write
$$
F=f\times f'=\id_Z,\qquad
G=g\times g',\quad G(x,y)=(x,y_0).
$$
Let $a\in H^N(Z;\Q)$ and $b\in H^m(Z;\Q)$
be the pullbacks of the cohomology generators
of the respective sphere factors.
By the K\"unneth theorem, $ab\neq 0$.

Consider the class
$$
u=p_1^*(ab)-p_2^*(ab)
\in H^{N+m}(Z\times Z;\Q),
$$
where $p_1,p_2:Z\times Z\to Z$
are the canonical projections.
Since
$\Delta_Z^*u=ab-ab=0$
and $N+m>m$, we have $u\in J_{>m}(Z)$.
Furthermore, $G^*b=0$, and hence
$$
(F,G)^*u=F^*(ab)-G^*(ab)=ab\neq 0.
$$
Theorem~\ref{cohom} therefore gives
$$
\W^m(F,G)\geq 1.
$$

Let $\{V_0,V_1\}$ be an open cover of $S^m$
by contractible subsets.
For each $i$, the inclusion $V_i\hookrightarrow S^m$
is homotopic to the constant map with value $y_0$.
Consequently,
$$
F|_{S^N\times V_i}
\simeq G|_{S^N\times V_i}.
$$
Thus $D(F,G)\leq 1$, and by
Proposition~\ref{basic},
$$
\W^m(F,G)\leq D(F,G)\leq 1.
$$
Therefore $\W^m(F,G)=1$.
If $m\geq 2$, all the spaces involved
are simply connected.
\end{proof}

\section{Wedge-relative topological complexity and computations}\label{sec:tc}

\begin{definition}
Let $Y$ be a path-connected CW complex.
The wedge-relative Clapp--Puppe topological complexity
of $Y$ is defined by
$$
\WT^m(Y)=\W^m(p_1,p_2),
$$
where $p_1,p_2:Y\times Y\to Y$ are the canonical
projections.
\end{definition}

\begin{proposition}\label{TCbasic}
For any path-connected CW complex $Y$, one has
$$
\W^m(\id_Y,c_{y_0})
\leq\WT^m(Y)
\leq D_{\mathrm{CP}}^m(p_1,p_2)
\leq\min\{\TC(Y),\C^m(Y\times Y)\}.
$$
Moreover, if $Y$ is $m$-connected, then
$\WT^m(Y)=\TC(Y).$
In particular, $\WT^0(Y)=\TC(Y)$.
\end{proposition}

\begin{proof}
Consider the inclusion $i:Y\to Y\times Y$ given by
$i(y)=(y,y_0)$. Since $p_1i=\id_Y$ and
$p_2i=c_{y_0}$, Proposition~\ref{functor} gives
$$
\W^m(\id_Y,c_{y_0})
=\W^m(p_1i,p_2i)
\leq\W^m(p_1,p_2)
=\WT^m(Y).
$$
The remaining inequalities follow from
Propositions~\ref{compare} and \ref{catcomparison}
and the equality $D(p_1,p_2)=\TC(Y)$.

If $Y$ is $m$-connected, then
Proposition~\ref{connectedtarget} yields
$$
\WT^m(Y)=\W^m(p_1,p_2)
=D(p_1,p_2)=\TC(Y).
$$
Since $Y$ is path-connected, the last assertion
follows by taking $m=0$.
\end{proof}

\begin{corollary}\label{TCdimension}
Let $Y$ be a finite polyhedron of dimension $d$.
Then
$$
\WT^m(Y)\leq
\min\left\{
\TC(Y),
\left\lfloor\frac{2d}{m+1}\right\rfloor
\right\}.
$$
In particular, $\WT^m(Y)=0$ for $m\geq 2d$.
\end{corollary}

\begin{proof}
Since $Y\times Y$ admits a triangulation of
dimension $2d$, Theorem~\ref{dimension} gives
$$
\WT^m(Y)\leq\C^m(Y\times Y)
\leq\left\lfloor\frac{2d}{m+1}\right\rfloor.
$$
The assertion follows from Proposition~\ref{TCbasic}.
\end{proof}

The dimensional upper bound, together with the
cohomological estimate of Theorem~\ref{cohom},
determines the wedge-relative topological complexity
in the range $m\geq\dim Y$ for finite polyhedra
with nontrivial top-dimensional cohomology.

\begin{proposition}\label{TCtopdegree}
Let $Y$ be a finite polyhedron of dimension $d\geq 1$.
Suppose that $H^d(Y;R)\neq 0$ for some field $R$.
Then
$$
\WT^m(Y)=0
\quad\Longleftrightarrow\quad
m\geq 2d.
$$
Moreover,
$$
\WT^m(Y)=1
\qquad\text{for }d\leq m<2d.
$$
\end{proposition}

\begin{proof}
Let $a\in H^d(Y;R)$ be a nonzero class.
By the K\"unneth theorem,
$$
u=p_1^*a\smile p_2^*a
\in H^{2d}(Y\times Y;R)
$$
is nonzero. Since $\dim Y=d\geq 1$, we have
$a^2=0$, and hence
$\Delta_Y^*u=a^2=0.$
Thus $u\in J_{>m}(Y)$ whenever $m<2d$.
As $(p_1,p_2)=\id_{Y\times Y}$, we obtain
$(p_1,p_2)^*u=u\neq 0.$
It follows from Theorem~\ref{cohom} that
$\WT^m(Y)\geq 1 \text{for }m<2d.$
On the other hand, Corollary~\ref{TCdimension}
gives $\WT^m(Y)=0$ for $m\geq 2d$.
This proves the first assertion.

If $d\leq m<2d$, then
Corollary~\ref{TCdimension} yields
$$
1\leq\WT^m(Y)
\leq\left\lfloor\frac{2d}{m+1}\right\rfloor
=1.
$$
Consequently, $\WT^m(Y)=1$.
\end{proof}

\begin{corollary}\label{TCmanifold}
Let $M$ be a closed connected triangulable manifold
of dimension $d\geq 1$. Then
$$
\WT^m(M)=
\begin{cases}
1, & d\leq m<2d,\\
0, & m\geq 2d.
\end{cases}
$$
Furthermore, $\WT^m(M)\geq 1$ for $m<2d$.
\end{corollary}

\begin{proof}
By Poincar\'e duality with $\mathbb Z_2$ coefficients,
$$
H^d(M;\mathbb Z_2)\cong\mathbb Z_2.
$$
The assertion follows from
Proposition~\ref{TCtopdegree}.
\end{proof}

We now compute the wedge-relative topological
complexity of spheres.

\subsection{Spheres}

\begin{corollary}\label{sphereconstant}
For $n\geq 1$,
$$
\W^m(\id_{S^n},c)=
\begin{cases}
1, & 0\leq m<n,\\
0, & m\geq n.
\end{cases}
$$
\end{corollary}

\begin{proof}
If $m<n$, Corollary~\ref{constantcohom} applied
to a generator of $H^n(S^n;R)$ gives
$$
1\leq\W^m(\id_{S^n},c)
\leq D(\id_{S^n},c)=1.
$$
If $m\geq n$, the assertion follows from
Theorem~\ref{dimension}.
\end{proof}

\begin{theorem}\label{TCsphere}
For every $n\geq 1$ and $m\geq 0$,
$$
\WT^m(S^n)=
\begin{cases}
2, & 0\leq m<n,\quad n\text{ even},\\
1, & 0\leq m<n,\quad n\text{ odd},\\
1, & n\leq m<2n,\\
0, & m\geq 2n.
\end{cases}
$$
\end{theorem}

\begin{proof}
Suppose first that $m<n$. Since $S^n$ is
$(n-1)$-connected, Proposition~\ref{TCbasic} gives
$$
\WT^m(S^n)=\TC(S^n).
$$
The classical computation of the reduced topological
complexity of spheres \cite{farber} yields
$$
\TC(S^n)=
\begin{cases}
1, & n\text{ odd},\\
2, & n\text{ even}.
\end{cases}
$$
The remaining cases follow from
Proposition~\ref{TCtopdegree}, since
$H^n(S^n;\Q)\neq 0$.
\end{proof}

\subsection{Tori}

\begin{theorem}\label{toruscat}
For every $d\geq 1$ and $m\geq 0$,
$$
\W^m(\id_{T^d},c)
=\C^m(T^d)
=\left\lfloor\frac{d}{m+1}\right\rfloor.
$$
\end{theorem}

\begin{proof}
Let
$$
H^*(T^d;\Q)=\Lambda_{\Q}(x_1,\ldots,x_d),
\qquad \deg x_i=1,
$$
and set $r=\lfloor d/(m+1)\rfloor$.
If $r=0$, the assertion follows from
Theorem~\ref{dimension}.

Suppose that $r\geq 1$. For $1\leq i\leq r$,
define
$$
u_i=
\prod_{j=(i-1)(m+1)+1}^{i(m+1)}x_j.
$$
Then $\deg u_i=m+1$ and
$$
u_1\cdots u_r
=x_1\cdots x_{r(m+1)}\neq 0.
$$
By Corollary~\ref{constantcohom},
$$
\W^m(\id_{T^d},c)\geq r.
$$
On the other hand, Proposition~\ref{catcomparison}
and Theorem~\ref{dimension} give
$$
\W^m(\id_{T^d},c)
\leq\C^m(T^d)
\leq\left\lfloor\frac{d}{m+1}\right\rfloor=r.
$$
This proves both equalities.
\end{proof}

In particular, the dimension estimate in
Theorem~\ref{dimension} is sharp.

\begin{theorem}\label{torusTC}
For every $d\geq 1$ and $m\geq 0$,
$$
\WT^m(T^d)
=\min\left\{
d,\left\lfloor\frac{2d}{m+1}\right\rfloor
\right\}.
$$
\end{theorem}

\begin{proof}
Since $\TC(T^d)=d$, Corollary~\ref{TCdimension}
gives
$$
\WT^m(T^d)
\leq\min\left\{
d,\left\lfloor\frac{2d}{m+1}\right\rfloor
\right\}.
$$

For the lower bound, write
$$
H^*(T^d\times T^d;\Q)
=\Lambda_{\Q}(x_1,\ldots,x_d,y_1,\ldots,y_d),
$$
where $x_i$ and $y_i$ are the degree-one generators
corresponding to the first and second factors,
respectively.

Set
$a_i=x_i, b_i=y_i-x_i.$
Then
$$
H^*(T^d\times T^d;\Q)
=\Lambda_{\Q}(a_1,\ldots,a_d,b_1,\ldots,b_d).
$$
Moreover, $\Delta_{T^d}^*b_i=0$, so
$b_i\in J(T^d)$ for every $i$.

Let
$$
r=\min\left\{
d,\left\lfloor\frac{2d}{m+1}\right\rfloor
\right\}.
$$
If $r=0$, the assertion follows from the upper bound.
Suppose that $r\geq 1$.

Since $r(m+1)\leq 2d$, we may choose $rm$ distinct
generators
$v_1,\ldots,v_{rm}$
from the set
$$
\{a_1,\ldots,a_d,b_{r+1},\ldots,b_d\}.
$$
For $1\leq i\leq r$, define
$$
u_i=b_i
\prod_{j=(i-1)m+1}^{im}v_j,
$$
where the product is understood to be $1$ if $m=0$.

Since $J(T^d)$ is an ideal and
$\deg u_i=m+1$, we have $u_i\in J_{>m}(T^d)$.
Furthermore,
$$
u_1\cdots u_r
=\pm b_1\cdots b_r v_1\cdots v_{rm}\neq 0,
$$
because all the generators appearing in this
product are distinct.

As $(p_1,p_2)=\id_{T^d\times T^d}$,
Theorem~\ref{cohom} gives
$$
\WT^m(T^d)\geq r.
$$
Together with the upper bound, this proves
the assertion.
\end{proof}

For a path-connected topological group $G$, the
classical equality $\TC(G)=\cat(G)$ holds.
Theorems~\ref{toruscat} and \ref{torusTC} show that
the corresponding equality for the wedge-relative
invariants fails in general. Indeed,
$$
\WT^1(T^d)=d,
\qquad
\W^1(\id_{T^d},c)
=\left\lfloor\frac d2\right\rfloor.
$$
In particular, the difference between these two
invariants is unbounded.

\subsection{Complex projective spaces}

\begin{theorem}\label{CPn}
Let $d\geq 1$ and $m\geq 0$, and put
$s=\lfloor m/2\rfloor+1$. Then
$$
\W^m(\id_{\mathbb{CP}^d},c)
=\C^m(\mathbb{CP}^d)
=\left\lfloor\frac{d}{s}\right\rfloor.
$$
\end{theorem}

\begin{proof}
Recall that
$$
H^*(\mathbb{CP}^d;\Q)
=\Q[a]/(a^{d+1}),
\qquad \deg a=2.
$$
Set $r=\lfloor d/s\rfloor$.
If $r\geq 1$, then $\deg(a^s)=2s>m$ and
$$
(a^s)^r=a^{sr}\neq 0.
$$
By Corollary~\ref{constantcohom},
$\W^m(\id_{\mathbb{CP}^d},c)\geq r.$
For $r=0$, this inequality is immediate.

For the upper bound, partition the set
$\{0,\ldots,d\}$ of homogeneous coordinate indices
into $r+1$ blocks $B_0,\ldots,B_r$, each containing
at most $s$ elements.

For each block $B_i$, let
$$
U_i=\left\{
[z_0:\cdots:z_d]\in\mathbb{CP}^d:
\sum_{j\in B_i}|z_j|^2>0
\right\}.
$$
The sets $U_0,\ldots,U_r$ form an open cover of
$\mathbb{CP}^d$.

Let $P_i$ be the coordinate projective subspace
defined by
$$
P_i=\left\{
[z_0:\cdots:z_d]\in\mathbb{CP}^d:
z_j=0\text{ for }j\notin B_i
\right\}.
$$
Then $P_i\cong\mathbb{CP}^{|B_i|-1}$.

Define a retraction $r_i:U_i\to P_i$ by
$r_i([z_0:\cdots:z_d])=[w_0:\cdots:w_d],$
where
$$
w_j=
\begin{cases}
z_j, & j\in B_i,\\
0, & j\notin B_i.
\end{cases}
$$
The homotopy
$$
H_i([z_0:\cdots:z_d],t)
=[w_0(t):\cdots:w_d(t)],
$$
where
$$
w_j(t)=
\begin{cases}
z_j, & j\in B_i,\\
(1-t)z_j, & j\notin B_i,
\end{cases}
$$
defines a strong deformation retraction of $U_i$
onto $P_i$.

Since
$$
\dim P_i=2(|B_i|-1)
\leq 2(s-1)\leq m,
$$
the inclusion $U_i\hookrightarrow\mathbb{CP}^d$
factors up to homotopy through a CW complex of
dimension at most $m$. Consequently,
$\C^m(\mathbb{CP}^d)\leq r.$
Combining the lower and upper bounds with
Proposition~\ref{catcomparison}, we obtain
$$
r\leq\W^m(\id_{\mathbb{CP}^d},c)
\leq\C^m(\mathbb{CP}^d)\leq r.
$$
This proves the assertion.
\end{proof}

\begin{theorem}\label{CPTC}
For every $d\geq 1$ and $m\geq 0$,
$$
\WT^m(\mathbb{CP}^d)=
\left\lfloor\frac{2d}{\lfloor m/2\rfloor+1}\right\rfloor.
$$
\end{theorem}
\begin{proof}
Set $Y=\mathbb{CP}^d$, $s=\lfloor m/2\rfloor+1$ and $r=\lfloor 2d/s\rfloor$. Recall that
$$
H^*(Y\times Y;\Q)=\Q[x,y]/(x^{d+1},y^{d+1}),
\qquad \deg x=\deg y=2.
$$
Let $z=x-y$. Then $\Delta_Y^*z=0$ and
$$
z^{2d}=(-1)^d\binom{2d}{d}x^dy^d\neq 0.
$$
If $r\geq 1$, then $z^s\in J_{>m}(Y)$ since $2s>m$, and $(z^s)^r=z^{sr}\neq 0$ since $sr\leq 2d$. Theorem~\ref{cohom} gives $\WT^m(Y)\geq r$. For $r=0$ this bound is immediate.

For the upper bound, put $q=2s-1$. If $m$ is odd,
then $q=m$. If $m$ is even, then $q=m+1$, and the
standard product CW structure of $Y\times Y$ has
no cells of dimension $m+1$.
Proposition~\ref{missingcells} therefore gives
$$
\C^m(Y\times Y)=\C^q(Y\times Y)
$$
in either case. Since $Y\times Y$ is a finite
polyhedron of dimension $4d$,
Proposition~\ref{TCbasic} and
Theorem~\ref{dimension} yield
$$\WT^m(Y)\leq\C^m(Y\times Y)=\C^q(Y\times Y)\leq\left\lfloor\frac{4d}{q+1}\right\rfloor=\left\lfloor\frac{2d}{s}\right\rfloor=\left\lfloor
\frac{2d}{\lfloor m/2\rfloor+1}
\right\rfloor.
$$
Combining the upper and lower bounds completes
the proof.
\end{proof}

We would like to conclude the paper with the following question.

\begin{question}
Compute $\WT^m(S^{n_1}\times\cdots\times S^{n_r})$
for arbitrary positive integers $n_1,\ldots,n_r$
and $m\geq 0$. In particular, how do the dimensions
and parities of the sphere factors determine these values?
\end{question}

\section{Acknowledgements}
The author acknowledges the use of several AI tools during the study. The
main mathematical arguments are obtained by the author. OpenAI ChatGPT assisted in revising/writing the final version.


\begin{thebibliography}{99}
\bibitem{AS} M. Arkowitz and J. Strom, The sectional category of a map, Proc. Roy. Soc. Edinburgh Sect. A 134 (2004), 639--652.
\bibitem{CP} M. Clapp and D. Puppe, Invariants of the Lusternik--Schnirelmann type and the topology of critical sets, Trans. Amer. Math. Soc. 298 (1986), 603--620.
\bibitem{DK} A. Dranishnikov and N. Kuanyshov, On the LS-category of group homomorphisms, Math. Z. 305 (2023), article 14.
\bibitem{farber} M. Farber, Topological complexity of motion planning, Discrete Comput. Geom. 29 (2003), 211--221.
\bibitem{fox} R. H. Fox, On the Lusternik--Schnirelmann category, Ann. of Math. (2) 42 (1941), 333--370.
\bibitem{GC} J. M. Garc\'ia-Calcines, Relative sectional category revisited, Expo. Math. 42 (2024), 125590.
\bibitem{Knil} N. Kuanyshov, On the LS-category of homomorphism of almost nilpotent groups, Topology Appl. 342 (2024), 108776.
\bibitem{Ktor} N. Kuanyshov, On the LS-category of homomorphism of groups with torsion, Algebra Discrete Math. 36 (2023), 166--178.
\bibitem{distance} E. Mac\'ias-Virg\'os and D. Mosquera-Lois, Homotopic distance between maps, Math. Proc. Cambridge Philos. Soc. 172 (2022), 73--93.
\bibitem{mDistance} E. Mac\'ias-Virg\'os, D. Mosquera-Lois and J. Oprea, $m$-homotopic distance, Topology Appl. 339 (2023), 108589.
\bibitem{OSmix} J. Oprea and J. Strom, Mixing categories, Proc. Amer. Math. Soc. 139 (2011), 3383--3392.
\bibitem{OSskeleta} J. Oprea and J. Strom, Lusternik--Schnirelmann category, complements of skeleta and a theorem of Dranishnikov, Algebr. Geom. Topol. 10 (2010), 1165--1186.
\bibitem{DH} J.-P. Doeraene and M. El Haouari, Axiomatic sectional category, topological complexity, and homotopic distance, preprint, arXiv:2503.06969, 2025.
\bibitem{whiteheadbook} G. W. Whitehead, Elements of Homotopy Theory, Graduate Texts in Mathematics 61, Springer, New York, 1978.
\end{thebibliography}
\end{document}